\documentclass[11pt,a4paper]{article}
\usepackage[hmargin=25mm,vmargin=21mm]{geometry}
\usepackage{amsmath,amssymb,amsthm,graphicx,float}
\usepackage{authblk}
\graphicspath{{fig/}{./}}
\usepackage[hidelinks]{hyperref}

\newtheorem{thm}{Theorem}

\theoremstyle{definition}
\newtheorem{df}{Definition}

\newcommand{\HH}{\mathbb H}
\newcommand{\DD}{\mathbb D}
\newcommand{\ZZ}{\mathbb Z}
\newcommand{\CC}{\mathbb C}
\newcommand{\RR}{\mathbb R}
\newcommand{\GT}{\Gamma_\theta}

\newcommand{\pic}[3][.94]{%
	\begin{figure}[H]
		\centering
		\includegraphics[width=#1\linewidth]{#2.pdf}
		\caption{#3}
\end{figure}}

\title{Tight Frames in Bergman Spaces\\
and the Farey Tessellation}

\author[1]{G.\,G. Amosov}

\author[2]{S.\,P. Poboroznyuk\thanks {The work of S. P. Poboroznyuk on Sections 5 and 6 was carried out with the financial support of the Ministry of Science and Higher Education of the Russian Federation in the framework of a scientific project under agreement no. 075-15-2025-013.}}

\affil[1]{Steklov Mathematical Institute of Russian Academy of Sciences}

\affil[1,2]{St.-Petersburg State University}

\date{}

\begin{document}
	\maketitle

	\begin{abstract}
		We construct Parseval frames generated by orbits of rational functions in weighted
		Bergman spaces on the upper half-plane with weight \(y^{2m-1}\), \(m\in\mathbb N\).
		We relate the frame coefficients of normalized reproducing kernels to the volumes of
		the portions of the unit ball in \(\mathbb R^{2m}\) lying over triangles of the
		Farey tessellation in the Klein model. Our constructions use \(m\) windows for the
		theta group, \(2m\) windows for the principal congruence subgroup of level \(2\),
		and \(\lceil m/3\rceil\) windows for the modular group. For the theta group and the
		modular group, we prove that these numbers of windows are minimal among
		constructions that preserve the contribution of each triangle of the tessellation.
		In the weighted Bergman spaces \(A^2_\alpha(\mathbb H)\) with weight
		exponents \(\alpha=1,3,5\), explicit rational frame vectors for the
		modular group were obtained.
	\end{abstract}

\section{Introduction}

Romero and van Velthoven \cite{RV} studied the existence of frame vectors for discrete
series representations restricted to lattices. Jones posed the problem of explicitly
constructing a vector in a Bergman space whose orbit under the modular group forms an
orthonormal basis
\cite{Jones}.

Diamantis and Rolen \cite{DR} proposed a construction of Parseval frames for Fuchsian groups
of finite covolume based on the polar decomposition of operators. In their notation, the
Bergman space with weight $y^\alpha$ corresponds to the parameter $s=\alpha+2$. In
particular, for the modular group and $1<s\leq 13$, they constructed vectors whose orbits
form Parseval frames \cite[Theorem~3.5]{DR}. At the critical value $s=13$, such an orbit is
an orthonormal basis. Abreu \cite{Abreu} also gave a computable construction of the
corresponding vector.

We give a geometric construction of Parseval frames generated by orbits of rational
functions in the Bergman spaces $A^2_{2m-1}(\HH)$, $m\in\mathbb N$, on the upper half-plane
$\HH$ with measure $y^{2m-1}\,dx\,dy$. The construction uses a relation between the frame
coefficients of normalized reproducing kernels and Euclidean volumes associated with the
Farey tessellation.

For weight \(1\), the squared frame coefficient of a normalized reproducing
kernel equals the fraction of the Klein disk (see~\eqref{klein-image}) occupied by the corresponding
Farey triangle. The theta group counts each triangle once, and the modular
group counts it three times. The criterion of Diamantis and Rolen
\cite[Proposition~2.5]{DR} gives a Parseval frame for the theta group and
a tight frame with bound \(3\) for the modular group.

Kalinin \cite{Kal} also studied geometric identities involving sums of triangle areas over
Farey pairs. In his work, the triangles are formed by tangents to the graph of a concave
function.

For every positive odd weight \(\alpha=2m-1\), the sum of the squared
frame coefficients associated with a triangle equals the fraction of the
unit ball in \(\RR^{2m}\) lying over that triangle. Evaluating this volume
in barycentric coordinates yields rational windows. The frame identity
follows by adding the volumes over the Farey tessellation.

We reduce the number of windows by using the action of the stabilizer of $\Delta$ on the
space of numerators of the resulting rational functions. For every $m\in\mathbb N$, this
gives Parseval frames in $A^2_{2m-1}(\HH)$ with $m$ rational windows for the theta group
$\GT$, $2m$ windows for the principal congruence subgroup $\Gamma(2)$ of level $2$, and
$\lceil m/3\rceil$ windows for the modular group
$\mathrm{PSL}_2(\ZZ)$.

For the theta group and the modular group, we prove that these numbers of windows are
minimal among constructions that preserve the contribution of each triangle to the Berezin
function.

In particular, for each of the weights $1,3,5$, we obtain an explicit rational function
whose orbit under the modular group forms a Parseval frame in the corresponding Bergman
space.

	\section{Spaces and the Group Action}

	Our windows belong to the weighted Bergman spaces
	\(A^2_{2m-1}(\HH)\) on the upper half-plane, with measure
	\(y^{2m-1}\,dx\,dy\).
	
	\begin{df}
		The upper half-plane and the unit disk are denoted by \(\HH\) and
		\(\DD\), respectively.
		\[
		\HH=\{z=x+iy\in\CC:y>0\},
		\qquad
		\DD=\{w\in\CC:|w|<1\}.
		\]
		Write \(\lambda_n\)
		for Lebesgue measure on \(\RR^n\). In integrals over \(\HH\) and \(\DD\), we
		identify \(\CC\) with \(\RR^2\). For \(\alpha>-1\), the Bergman space
		\(A^2_\alpha(\HH)\) is the Hilbert space of holomorphic functions on \(\HH\) with
		finite norm associated with the inner product
		\[
		\langle h,f\rangle_\alpha
		=\int_{\HH}h(z)\overline{f(z)}\,y^\alpha\,d\lambda_2(z),
		\qquad
		\|h\|_\alpha^2=\langle h,h\rangle_\alpha .
		\]
		Throughout the sequel, \(m=1,2,\ldots\) and \(\alpha=2m-1\).
	\end{df}
	
	\begin{df}
		A family \((u_j)_{j\in J}\) in a Hilbert space \(\mathcal H\) is called a frame if
		for some \(0<A\le B<\infty\),
		\[
		A\|h\|^2\le\sum_{j\in J}|\langle h,u_j\rangle|^2
		\le B\|h\|^2,\qquad h\in\mathcal H.
		\]
		If \(A=B\) can be chosen, the frame is called tight. When \(A=B=1\), it is called a
		Parseval frame. We assume that \(J\) is countable. The space \(\ell^2(J)\) consists
		of families \((c_j)_{j\in J}\) with finite norm \((\sum_j|c_j|^2)^{1/2}\).
	\end{df}
	
	\begin{df}
		The modular group is the group
		\[
		G=\mathrm{PSL}_2(\ZZ)=\mathrm{SL}_2(\ZZ)/\{I,-I\},
		\qquad
		\mathrm{SL}_2(\ZZ)=
		\left\{g=\begin{pmatrix}a&b\\c&d\end{pmatrix}:
		a,b,c,d\in\ZZ,\ ad-bc=1\right\}.
		\]
		To a matrix $g\in G$ we associate the transformation and the operator
		\begin{equation}\label{act}
			gz=\frac{az+b}{cz+d},\qquad
			(U_g h)(z)=(cz+d)^{-2m-1}h(gz).
		\end{equation}
		Consider the matrices
		\[
		T=\begin{pmatrix}1&1\\0&1\end{pmatrix},
		\qquad
		\sigma=\begin{pmatrix}0&-1\\1&0\end{pmatrix},
		\qquad
		R=\begin{pmatrix}0&-1\\1&-1\end{pmatrix}.
		\]
		The corresponding linear fractional transformations are
		\[
		Tz=z+1,\qquad
		\sigma z=-\frac1z,\qquad
		Rz=\frac1{1-z}.
		\]
		Note that \(R=\sigma T^{-1}\) and that \(\sigma^2=R^3=I\) in \(G\).
		
		In terms of the generators above, we have
		\[
		G=\mathrm{PSL}_2(\mathbb Z)=\langle T,\sigma\rangle,
		\qquad \GT=\langle T^2,\sigma\rangle,
		\qquad \Gamma(2)=\langle T^2,\sigma T^2\sigma^{-1}\rangle.
		\]
		The group \(\GT\) is called the theta group, and \(\Gamma(2)\) is the principal
		congruence subgroup of level \(2\) \cite[Definition~35.4.5]{Voight}.
		
		An additional operation “-” is defined on the group $G$, such that for each $g\in G$, the element $-g\in G$.
		Reduction modulo \(2\) is well defined on \(G\), since a matrix $g$
		and its negative $-g$ have the same reduction modulo \(2\).
		The two subgroups have the following matrix descriptions.
		\[
		\Gamma(2)=\{g\in G\colon g\equiv I\pmod{2}\},
		\qquad
		\GT=\{g\in G\colon g\bmod 2\in\{I,\sigma\}\}.
		\]
		\end{df}
		
		\begin{df}
		Let \(\Gamma\) be a subgroup of \(G\) and
		\(f\in A^2_\alpha(\HH)\).
		We call the family
		\(
		\{U_gf\}_{g\in\Gamma}
		\)
		the orbit of \(f\) under \(\Gamma\). We call the generating vectors windows.

		A single window \(f\) generates a Parseval frame under \(\Gamma\) if
		\[
		\sum_{g\in\Gamma}|\langle h,U_gf\rangle_\alpha|^2
		=\|h\|_\alpha^2,\qquad h\in A^2_\alpha(\HH).
		\]
		More generally, the orbits of windows \(f_1,\ldots,f_N\) form a
		Parseval frame if
		\[
		\sum_{j=1}^{N}\sum_{g\in\Gamma}|\langle h,U_gf_j\rangle_\alpha|^2
		=\|h\|_\alpha^2,\qquad h\in A^2_\alpha(\HH).
		\]
		
		For each group element, we choose one of its two representatives in
		\(\mathrm{SL}_2(\mathbb Z)\). Replacing \(g\) by \(-g\) changes the sign of \(U_gf\)
		and leaves the frame inequalities unchanged.
		\end{df}
		
		We check how multiplication of matrices relates to composition of the associated
		operators. Take two arbitrary matrices
		\[
		g=\begin{pmatrix}a&b\\c&d\end{pmatrix},
		\qquad
		s=\begin{pmatrix}a'&b'\\c'&d'\end{pmatrix}
		\in\mathrm{SL}_2(\mathbb Z).
		\]
		Their product is
		\[
		sg=
		\begin{pmatrix}
		a'a+b'c & a'b+b'd\\
		c'a+d'c & c'b+d'd
		\end{pmatrix}.
		\]
		By the definitions of \(U_g\) and \(U_s\),
		\[
		(U_gU_sh)(z)
		=\frac{(U_sh)(gz)}{(cz+d)^{2m+1}}
		=\frac{h(s(gz))}
		{(cz+d)^{2m+1}(c'gz+d')^{2m+1}}.
		\]
		Since
		\[
		(cz+d)(c'gz+d')
		=(cz+d)\left(c'\frac{az+b}{cz+d}+d'\right)
		\]
		\[
		=c'(az+b)+d'(cz+d)
		=(c'a+d'c)z+c'b+d'd,
		\]
		the coefficients of the resulting linear polynomial agree with the entries in the bottom row of \(sg\). Hence
		\[
		(U_gU_sh)(z)
		=\frac{h((sg)z)}
		{\bigl((c'a+d'c)z+c'b+d'd\bigr)^{2m+1}}
		=(U_{sg}h)(z).
		\]
		Thus
		\[
		\boxed{U_gU_s=U_{sg}.}
		\]

We show that \(U_g\) is unitary on \(A^2_\alpha(\HH)\), where \(\alpha=2m-1\). Let
\(z=x+iy\), \(\xi=gz\), and \(\eta=\operatorname{Im}\xi\). Subtracting the complex conjugate
from \(gz\) gives
\[
gz-\overline{gz}
=\frac{(az+b)(c\bar z+d)-(a\bar z+b)(cz+d)}{|cz+d|^2}
=\frac{(ad-bc)(z-\bar z)}{|cz+d|^2}.
\]
Since \(ad-bc=1\), division by \(2i\) gives
\[
\eta=\frac{y}{|cz+d|^2}.
\]
The derivative of the linear fractional transformation is
\[
g'(z)=\frac{a(cz+d)-c(az+b)}{(cz+d)^2}
=\frac{1}{(cz+d)^2}.
\]
The Jacobian of the change of variables \(\xi=gz\) is \(|g'(z)|^2\). Hence
\[
\eta^{2m-1}\,d\lambda_2(\xi)
=\frac{y^{2m-1}}{|cz+d|^{4m-2}}
\frac{d\lambda_2(z)}{|cz+d|^4}
=\frac{y^{2m-1}\,d\lambda_2(z)}{|cz+d|^{4m+2}}.
\]
By \eqref{act}, the squared modulus of \((U_gh)(z)\) contains the same denominator
\(|cz+d|^{4m+2}\). Substituting the formula for \(U_g\) and changing variables to \(\xi=gz\)
gives
\[
\|U_gh\|_\alpha^2
=\int_{\HH}|h(gz)|^2
\frac{y^{2m-1}\,d\lambda_2(z)}{|cz+d|^{4m+2}}
=\int_{\HH}|h(\xi)|^2\eta^{2m-1}\,d\lambda_2(\xi)
=\|h\|_\alpha^2.
\]
Taking \(s=g^{-1}\) in \(U_gU_s=U_{sg}\) gives
\(U_gU_{g^{-1}}=U_{g^{-1}}U_g=U_I\).
Thus \(U_g\) is a surjective isometry and hence is unitary.
	
	\section{The Reproducing Kernel and the Berezin Function}\label{sec:berezin}
	
The reproducing kernel expresses point evaluation as an inner product.
	
	\begin{df}
		A reproducing kernel is a function \(K(w,z)\) such that \(K_z=K(\cdot,z)\in
		A^2_\alpha(\HH)\) and
		\(\langle h,K_z\rangle_\alpha=h(z)\).
		Since \(\|K_z\|_\alpha^2=K_z(z)=K(z,z)\), the normalized
		reproducing kernel is given by
		\begin{equation}\label{normalized-kernel}
		    k_z=\frac{K_z}{\sqrt{K(z,z)}}.
		\end{equation}

		For a countable family \((u_j)\), its Berezin function is the sum
		\[
		\mathcal B(z)=\sum_j|\langle u_j,k_z\rangle_\alpha|^2
		=\frac{\sum_j|u_j(z)|^2}{K(z,z)}.
		\]
		We allow the value \(+\infty\) until convergence has been established. For a frame
		with frame operator \(Sh=\sum_j\langle h,u_j\rangle_\alpha u_j\), we have \(\mathcal
		B(z)=\langle Sk_z,k_z\rangle_\alpha\). This is the covariant symbol of \(S\) in the
		sense of \cite{Ber}.
	\end{df}
	
	\begin{df}
		For fixed \(z=x+iy\), the map from the disk to the upper half-plane and its inverse
		are given by
		\begin{equation}\label{cayley-map}
		\phi_z(w)=x+iy\frac{1+w}{1-w},\qquad C_z(\xi)=\frac{\xi-z}{\xi-\bar z}.
		\end{equation}
	\end{df}
	
In the space \(A^2_\alpha(\HH)\) with measure
\((\operatorname{Im}\xi)^\alpha\,d\lambda_2(\xi)\)
the reproducing kernel is
\[
K(\xi,z)=\frac{\alpha+1}{4\pi}
\left(\frac{\xi-\bar z}{2i}\right)^{-(\alpha+2)}.
\]
This formula follows by transporting the weighted disk kernel \cite{ForelliRudin} under the
Cayley transform.

Let \(z=x+iy\) and \(\alpha=2m-1\). Substituting \(\xi=z\) and using \((z-\bar z)/(2i)=y\),
we obtain
\begin{equation}\label{kernel}
	K(z,z)=\frac{m}{2\pi y^{2m+1}},
	\qquad
	\mathcal B(z)=\frac{2\pi y^{2m+1}}{m}\sum_j|u_j(z)|^2.
\end{equation}
	
	For an arbitrary family, a two-sided estimate \(0<A\le \mathcal B(z)\le B<\infty\) on
	\(\HH\) alone does not imply the frame property. In the case of exact equality, the
	criterion of Diamantis and Rolen \cite[Proposition~2.5]{DR} applies. The orbit of a
	vector is a tight frame with bound \(A>0\) if and only if \(\mathcal B(z)\equiv A\). In
	particular, \(\mathcal B(z)\equiv 1\) is equivalent to the orbit being a Parseval frame.
	The same argument applies to a union of several orbits because the proof uses only the
	identity
	\(\sum_j |u_j(z)|^2=A K(z,z)\).
	
	\section{The Farey Tessellation in the Disk}

The distinct images of the ideal triangle with vertices \(0,1,\infty\)
under \(G\) form the Farey tessellation \cite[Chapter~1]{Hatcher}.
	
	\begin{df}
		An ideal triangle in \(\HH\) is bounded by three hyperbolic geodesics joining three
		distinct boundary points in pairs. Write \(\Delta\) for the ideal triangle with
		vertices \(0,1,\infty\). Its interior lies between
		\(\operatorname{Re} w=0\) and \(\operatorname{Re} w=1\) and above
		the semicircle with diameter \([0,1]\). For \(g\in G\) and a triangle
		\(P\), write \(gP=\{gw:w\in P\}\), using the action in \eqref{act}.
	\end{df}

	\begin{df}[Image in the Klein disk]
		For fixed \(z\in\HH\), let \(C_z\) be the Cayley map in \eqref{cayley-map}. The image of a hyperbolic triangle
		\(P\) in the Klein disk is denoted by \(D_z(P)\) and is given by
		\begin{equation}\label{klein-image}
		    D_z(P)=\kappa\bigl(C_z(P)\bigr),
		    \qquad
		    \kappa(w)=\frac{2w}{1+|w|^2}.
		\end{equation}
	\end{df}
	\pic{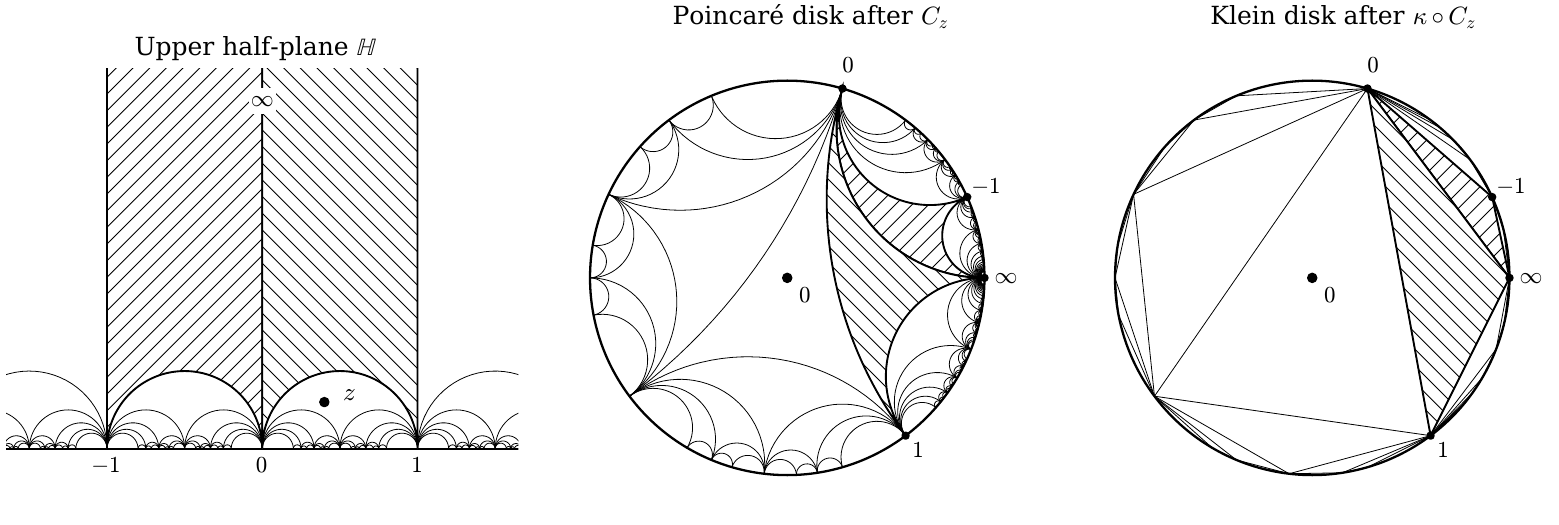}{A portion of the Farey tessellation in three models for \(z=0.4+0.3i\). The center panel shows the curvilinear triangles after applying \(C_z\), and the right panel shows their images in the Klein model.}
		
	The map \(\kappa\) fixes the unit circle pointwise and maps geodesics to chords
	\cite{Rat}. Indeed, a circle centered at \(b\) and orthogonal to the unit circle has
	equation
	\[
	|w-b|^2=|b|^2-1
	\quad\Longleftrightarrow\quad
	2\operatorname{Re}(w\bar b)=1+|w|^2
	\quad\Longleftrightarrow\quad
	\operatorname{Re}\bigl(\kappa(w)\bar b\bigr)=1.
	\]
	The last equation defines a straight line in Klein coordinates. Diameters are preserved
	because \(\kappa\) acts along radii.
	
	For each fixed \(z\), the map in \eqref{klein-image} sends the Farey
	tessellation \cite[Chapter~1]{Hatcher} to the triangles \(D_z(g\Delta)\).
	These triangles cover the unit disk and have pairwise disjoint interiors. Their sides have Lebesgue measure zero, so the areas sum to
	the area of the disk when each triangle is counted once.
	
	The stabilizer of \(\Delta\) in \(G\) consists of \(I,R,R^2\). The transformation \(R\)
	cyclically permutes \(0,1,\infty\). These are all the permutations that preserve the
	cyclic order, and a linear fractional transformation is determined by the images of
	three points. Thus each triangle occurs three times in the family \((g^{-1}\Delta)_{g\in
	G}\).
	
	The elements \(I,R,R^2\) also represent the left cosets of \(\GT\) in \(G\). Indeed,
	modulo \(2\), the group \(\GT\) is the stabilizer of the column \(v=(1,1)^t\), and
	\(v,Rv,R^2v\) run through all three nonzero columns. For every \(g\in G\), there is
	therefore a unique \(r\in\{0,1,2\}\) such that \(gv\equiv R^rv\pmod{2}\). Then
	\(R^{-r}g\in\GT\), which gives
	\begin{equation}\label{cosets}
		G=\GT\sqcup R\GT\sqcup R^2\GT.
	\end{equation}
	
	If \(g=R^rs\) with \(s\in\GT\), then
	\(g^{-1}\Delta=s^{-1}R^{-r}\Delta=s^{-1}\Delta\).
	Thus all three cosets produce the same family of triangles. For each triangle \(\tau\)
	of the tessellation, we obtain
	\begin{equation}\label{count}
		\#\{g\in G\colon g^{-1}\Delta=\tau\}=3,
		\qquad
		\#\{g\in\GT\colon g^{-1}\Delta=\tau\}=1.
	\end{equation}
	
	Finally, the description of \(\GT\) modulo \(2\) gives
	\begin{equation}\label{theta-cosets}
	    \GT=\Gamma(2)\sqcup\sigma\Gamma(2).
	\end{equation}

	\section{Triangle Area and Weight 1}

	The rational function \(f(z)=1/[\pi z(z-1)]\) belongs to \(A^2_1(\HH)\).  Near each pole
	\(t=0,1\), we have \(y|f(z)|^2=O(|z-t|^{-1})\), and at infinity,
	\(y|f(z)|^2=O(|z|^{-3})\). Both bounds are integrable with respect to planar
	Lebesgue measure. To compute the norm, first integrate in the horizontal variable:
	\[
	\int_{\RR}\frac{dx}{(x^2+y^2)((x-1)^2+y^2)}
	=\frac{2\pi}{y(1+4y^2)}.
	\]
	Thus
	\[
	\|f\|_1^2
	=\frac1{\pi^2}\int_0^\infty y\frac{2\pi}{y(1+4y^2)}\,dy
	=\frac2\pi\int_0^\infty\frac{dy}{1+4y^2}
	=\frac12.
	\]
	
	\begin{thm}\label{one}
		In \(A^2_1(\HH)\), the orbit of \(f(z)=1/[\pi z(z-1)]\) under \(\GT\) is a Parseval
		frame, and its orbit under \(G\) is a tight frame with bound \(3\).
	\end{thm}
	
	\begin{proof}
		Fix \(z=x+iy\in\HH\). For the matrix
		\(g=\left(\begin{smallmatrix}a&b\\c&d\end{smallmatrix}\right)\)
		set
		\[
		A=az+b,\qquad B=(a-c)z+b-d,\qquad C=cz+d.
		\]
		Since \(gz=A/C\) and \(gz-1=B/C\), substitution into the formula
		for \(f\) gives
		\[
		f(gz)=\frac{1}{\pi(gz)(gz-1)}
		=\frac{1}{\pi(A/C)(B/C)}
		=\frac{C^2}{\pi AB}.
		\]
		Using the definition of \(U_g\) in \eqref{act}, we obtain
		\[
		(U_gf)(z)=\frac{1}{C^3}f(gz)
		=\frac{1}{C^3}\cdot\frac{C^2}{\pi AB}
		=\frac{1}{\pi ABC}.
		\]
		The formula for the normalized kernel at weight \(1\) gives
		\[
		|\langle U_gf,k_z\rangle_1|^2
		=\frac{|(U_gf)(z)|^2}{K(z,z)}
		=2\pi y^3\left|\frac{1}{\pi ABC}\right|^2
		=\frac{2y^3}{\pi|ABC|^2}.
		\]
		
		We show that this term in the Berezin sum equals the area of \(D_z(g^{-1}\Delta)\)
		divided by \(\pi\). Here \(\Delta\) is the original ideal triangle with vertices
		\(0,1,\infty\). First find the vertices of \(g^{-1}\Delta\) in the upper half-plane
		model. Substituting \(0\) and \(1\) into \(g^{-1}t=(dt-b)/(a-ct)\) and taking the
		limit as \(t\to\infty\) gives
		\[
		g^{-1}0=-\frac ba,\qquad
		g^{-1}1=\frac{d-b}{a-c},\qquad
		g^{-1}\infty=-\frac dc.
		\]
		A zero denominator means that the corresponding vertex is at infinity.
		
		We now map these vertices to the unit circle by \(C_z(\xi)=(\xi-z)/(\xi-\bar z)\).
		For nonzero denominators, we obtain
		\[
		u_0=C_z\!\left(-\frac ba\right)
		=\frac{-b-az}{-b-a\bar z}
		=\frac{A}{\bar A},
		\qquad
		u_\infty=C_z\!\left(-\frac dc\right)
		=\frac{-d-cz}{-d-c\bar z}
		=\frac{C}{\bar C},
		\]
		\[
		u_1=C_z\!\left(\frac{d-b}{a-c}\right)
		=\frac{d-b-(a-c)z}{d-b-(a-c)\bar z}
		=\frac{B}{\bar B}.
		\]
		These formulas also hold for a vertex at infinity. For example, when \(a=0\), the
		number \(A=b\) is real and nonzero, so \(A/\bar A=1=C_z(\infty)\). In the other two
		cases, the corresponding number \(B\) or \(C\) is likewise real and nonzero.
		
		The map \(\kappa\) in \eqref{klein-image} from the Poincaré model to the Klein model fixes the unit circle and
		maps geodesics to line segments. Thus \(u_0,u_1,u_\infty\) are the vertices of the
		Euclidean triangle \(D_z(g^{-1}\Delta)\). Figure~\ref{fig:weight-one-vertices} shows
		the case \(g=\sigma\).
		
		\begin{figure}[!htbp]
			\centering
			\includegraphics[width=.73\linewidth,height=.29\textheight,keepaspectratio]{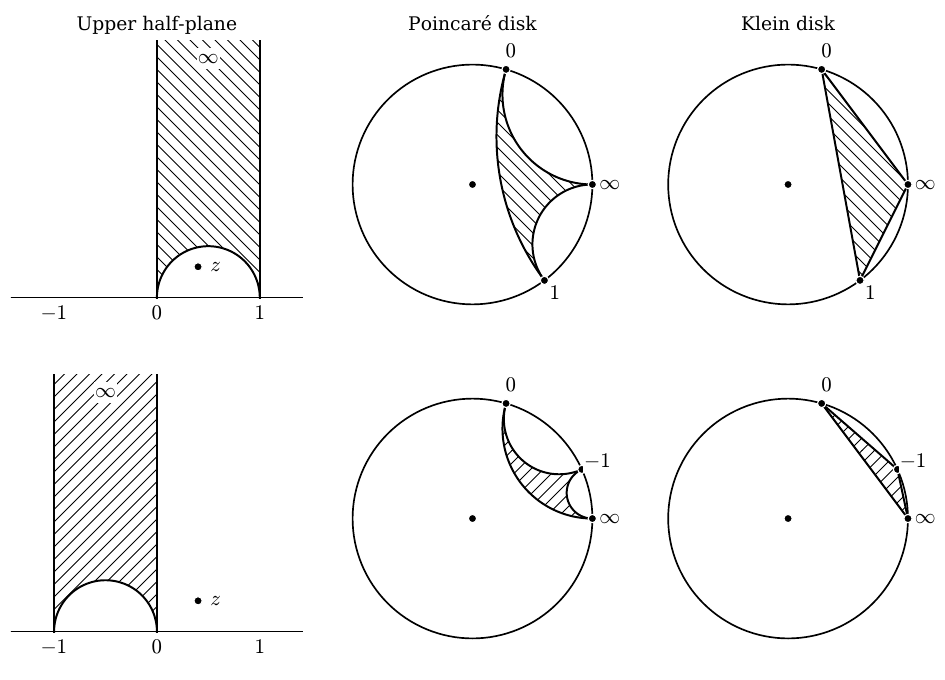}
			\caption{Images of \(\Delta\) and \(\sigma^{-1}\Delta\) for \(z=0.4+0.3i\). The transformation \(\sigma^{-1}\) maps the vertices \(0,1,\infty\) to \(\infty,-1,0\), respectively.}
			\label{fig:weight-one-vertices}
		\end{figure}
		
		We compute the side lengths. Subtracting the coordinates \(u_0\) and \(u_\infty\) gives
		\[
		u_0-u_\infty
		=\frac{A}{\bar A}-\frac{C}{\bar C}
		=\frac{A\bar C-C\bar A}{\bar A\bar C}.
		\]
		Expanding the numerator gives
		\[
		A\bar C-C\bar A
		=(az+b)(c\bar z+d)-(cz+d)(a\bar z+b)
		=(ad-bc)(z-\bar z)=2iy.
		\]
		Since \(B=A-C\), the other two numerators are
		\[
		A\bar B-B\bar A
		=A(\bar A-\bar C)-(A-C)\bar A=-2iy,
		\]
		\[
		B\bar C-C\bar B
		=(A-C)\bar C-C(\bar A-\bar C)=2iy.
		\]
		Hence the side lengths are
		\begin{equation}\label{sides}
			|u_0-u_1|=\frac{2y}{|AB|},\qquad
			|u_1-u_\infty|=\frac{2y}{|BC|},\qquad
			|u_0-u_\infty|=\frac{2y}{|AC|}.
		\end{equation}
		
		The area of a triangle inscribed in the unit circle equals one quarter of the
		product of its side lengths. Substituting the lengths from \eqref{sides} gives
		\begin{equation}\label{area}
			\lambda_2(D_z(g^{-1}\Delta))
			=\frac14\frac{2y}{|AB|}\frac{2y}{|BC|}\frac{2y}{|AC|}
			=\frac{2y^3}{|ABC|^2}.
		\end{equation}
		Consequently,
		\[
		|\langle U_gf,k_z\rangle_1|^2
		=\frac{\lambda_2(D_z(g^{-1}\Delta))}{\pi}.
		\]
		
		We now sum the triangle areas in a single Klein disk. By \eqref{count}, summation
		over \(\GT\) counts each triangle once, while summation over \(G\) counts it three
		times. Since the unit disk has area \(\pi\), the corresponding Berezin functions are
		identically \(1\) and \(3\). The result follows from the criterion of Diamantis and
		Rolen \cite[Proposition~2.5]{DR}.
	\end{proof}

	\section{Odd Weights, Volumes over Triangles, and Explicit Windows}
	
	At weight \(1\), the contribution of a single triangle to the Berezin function is its
	area in the Klein disk divided by the area of the disk. At weight \(2m-1\), we use the
	\(2m\)-dimensional unit ball \(B^{2m}\subset\RR^{2m}\). For a triangle \(D\),
	take the intersection of this ball with the prism \(D\times\RR^{2m-2}\).
	
	\paragraph{Volume over a triangle.}
	Integration over the transverse sections of the ball gives the volume above a triangle.
	Let \(D\) be a triangle in the unit disk. For \(m\ge2\), the section of the unit ball
	\(B^{2m}\) over \(u\in D\) has radius \(\sqrt{1-|u|^2}\) and dimension \(2m-2\). Its
	volume is proportional to \((1-|u|^2)^{m-1}\). Integrating over \(D\) and dividing by
	the same integral over the full disk gives
	\begin{equation}\label{volume-fiber}
		\frac{\lambda_{2m}\bigl(B^{2m}\cap
			(D\times\RR^{2m-2})\bigr)}{\lambda_{2m}(B^{2m})}
		=\frac{m}{\pi}\int_D(1-|u|^2)^{m-1}\,d\lambda_2(u),
	\end{equation}
	since the integral over the disk is
	\(2\pi\int_0^1(1-r^2)^{m-1}r\,dr=\pi/m\).
	For \(m=1\), this gives \(\lambda_2(D)/\pi\).
	
	\begin{figure}[!htbp]
		\centering
		\includegraphics[width=.73\linewidth,height=.29\textheight,keepaspectratio]{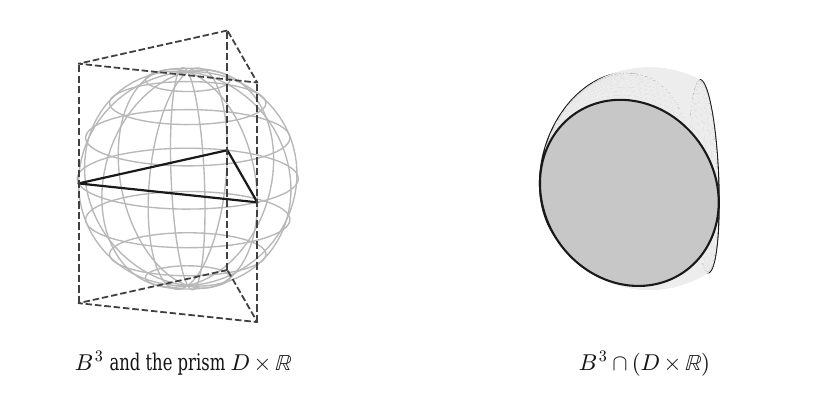}
		\caption{Intersection of the ball with the cylinder over the triangle.}
	\end{figure}
	
	\paragraph{Computation for a triangle in the tessellation.}
	We evaluate the volume integral in barycentric coordinates. Take
	\(D=D_z(g^{-1}\Delta)\), and let \(u_1,u_2,u_3\) be its vertices in the order
	corresponding to \(0,1,\infty\) in the original triangle \(\Delta\). Write a point
	inside \(D\) as
	\[
	u=t_1u_1+t_2u_2+t_3u_3,\qquad
	t_1,t_2,t_3\ge0,\qquad t_1+t_2+t_3=1.
	\]
	The numbers \(t_1,t_2,t_3\) give the weights of the three vertices in this average. Two
	variables suffice for integration because \(t_3=1-t_1-t_2\). The Jacobian in these
	variables equals twice the area of \(D\).
	
	All three vertices lie on the unit circle. Expanding the squares cancels the terms
	involving \(t_i^2\) and expresses the result in terms of the squared side lengths.
	\[
	1-|u|^2
	=(t_1+t_2+t_3)^2-|t_1u_1+t_2u_2+t_3u_3|^2
	=\sum_{i<j}t_it_j|u_i-u_j|^2.
	\]
	Substitute the side lengths from \eqref{sides}. As in the proof of Theorem~\ref{one},
	\(A=az+b\), \(B=(a-c)z+b-d\), and \(C=cz+d\) for the matrix
	\(g=\left(\begin{smallmatrix}a&b\\c&d\end{smallmatrix}\right)\).
	This gives
	\[
	1-|u|^2=\frac{4y^2}{|ABC|^2}
	\bigl(t_2t_3|A|^2+t_1t_3|B|^2+t_1t_2|C|^2\bigr).
	\]
	
	The multinomial formula gives
	\[
	\bigl(t_2t_3|A|^2+t_1t_3|B|^2+t_1t_2|C|^2\bigr)^{m-1}
	=\sum_{i+j+k=m-1}
	\frac{(m-1)!}{i!\,j!\,k!}
	(t_2t_3|A|^2)^i(t_1t_3|B|^2)^j(t_1t_2|C|^2)^k.
	\]
	The sum on the right is
	\[
	\sum_{i+j+k=m-1}
	\frac{(m-1)!}{i!\,j!\,k!}
	t_1^{j+k}t_2^{i+k}t_3^{i+j}|A^iB^jC^k|^2.
	\]
	Here and below, the indices \(i,j,k\) are nonnegative integers.
	To integrate such a term, we use the formula
	\[
	\int_0^1\int_0^{1-t_1}
	t_1^p t_2^q(1-t_1-t_2)^r\,dt_2\,dt_1
	=\frac{p!\,q!\,r!}{(p+q+r+2)!}.
	\]
	This follows by substituting \(t_2=(1-t_1)x\). The inner integral gives the factor
	\(q!\,r!/(q+r+1)!\), and the remaining integral in \(t_1\) gives the factor
	\(p!\,(q+r+1)!/(p+q+r+2)!\).
	
	In our case, \(p=j+k\), \(q=i+k\), and \(r=i+j\), so \(p+q+r+2=2m\).
	By \eqref{area}, the Jacobian is twice the area of \(D\), namely
	\(4y^3/|ABC|^2\). The Berezin function divides a sum of squared window values
	by \(K(z,z)\). To read off those values, multiply the volume fraction from
	\eqref{volume-fiber} by \(K(z,z)\) from \eqref{kernel}. The factors from the
	volume normalization, the Jacobian, and the power of \(1-|u|^2\) combine as
	follows.
	\[
	\frac{m}{2\pi y^{2m+1}}\frac{m}{\pi}\frac{4y^3}{|ABC|^2}
	\left(\frac{4y^2}{|ABC|^2}\right)^{m-1}
	=\frac{4^m m^2}{2\pi^2|ABC|^{2m}}.
	\]
	The volume fraction multiplied by the kernel is
	\[
	K(z,z)\frac{\lambda_{2m}\bigl(B^{2m}\cap
		(D\times\RR^{2m-2})\bigr)}{\lambda_{2m}(B^{2m})}
	\]
	and, after inserting the integrated multinomial terms, this equals
	\begin{equation}\label{volume-explicit}
	\frac{4^m m^2}{2\pi^2}
	\sum_{i+j+k=m-1}
	\frac{(m-1)!\,(j+k)!\,(i+k)!\,(i+j)!}
	{(2m)!\,i!j!k!}
	\left|\frac{A^iB^jC^k}{(ABC)^m}\right|^2.
	\end{equation}
	
	\paragraph{Rational windows.}
	At \(g=I\) we have \(D=D_z(\Delta)\) and \((A,B,C)=(z,z-1,1)\).
	Define \(f_{ijk}\) so that its squared modulus is the corresponding
	summand in \eqref{volume-explicit}:
	\begin{equation}\label{windows}
		f_{ijk}(z)=
		\frac{2^m m}{\pi}
		\sqrt{\frac{(m-1)!\,(j+k)!\,(i+k)!\,(i+j)!}
			{2(2m)!\,i!\,j!\,k!}}\,
		\frac{1}{z^{m-i}(z-1)^{m-j}},
		\qquad i+j+k=m-1.
	\end{equation}
	
	The pole at either \(0\) or \(1\) has order at most \(m\). At infinity, each window is
	\(O(|z|^{-m-1})\), since \((m-i)+(m-j)\ge m+1\). Thus the squared modulus of a window
	multiplied by \(y^{2m-1}\) has the integrable bounds \(O(|z-t|^{-1})\) near \(t=0,1\)
	and \(O(|z|^{-3})\) at infinity. Hence all the windows belong to \(A^2_{2m-1}(\HH)\).
	
	For arbitrary \(g\), first substitute \(gz=A/C\) and \(gz-1=B/C\) into
	the rational factor of \eqref{windows}:
	\[
	\frac{1}{(gz)^{m-i}(gz-1)^{m-j}}
	=\frac{1}{(A/C)^{m-i}(B/C)^{m-j}}
	=\frac{C^{2m-i-j}}{A^{m-i}B^{m-j}}
	=\frac{C^{m+1+k}}{A^{m-i}B^{m-j}}.
	\]
	The operator \(U_g\) contributes the factor \(C^{-(2m+1)}\). Thus the
	rational factor becomes
	\[
	\frac{1}{C^{2m+1}}\frac{C^{m+1+k}}{A^{m-i}B^{m-j}}
	=\frac{1}{A^{m-i}B^{m-j}C^{m-k}}
	=\frac{A^iB^jC^k}{(ABC)^m}.
	\]
	The numerical factor of the window remains the same, so
	\[
	(U_gf_{ijk})(z)
	=\frac{2^m m}{\pi}
	\sqrt{\frac{(m-1)!\,(j+k)!\,(i+k)!\,(i+j)!}
		{2(2m)!\,i!\,j!\,k!}}\,
	\frac{A^iB^jC^k}{(ABC)^m}.
	\]
	Squaring and summing recovers \eqref{volume-explicit}.
	Dividing by \(K(z,z)\) gives the local identity
	\begin{equation}\label{local}
		\sum_{i+j+k=m-1}|\langle U_gf_{ijk},k_z\rangle_\alpha|^2
		=
		\frac{\lambda_{2m}\bigl(B^{2m}\cap
			(D_z(g^{-1}\Delta)\times\RR^{2m-2})\bigr)}
		{\lambda_{2m}(B^{2m})}.
	\end{equation}
	
	\begin{thm}\label{many}
		Let \(m\in\mathbb N\) and \(\alpha=2m-1\). In the space \(A^2_{2m-1}(\HH)\), the
		union of the orbits of the rational functions \(f_{ijk}\) in \eqref{windows} under the theta group \(\GT\) is a Parseval frame. Under the modular group \(G\), the same functions generate a tight frame with bound \(3\).
	\end{thm}
	
	\begin{proof}
		Fix \(z\in\HH\). By \eqref{local}, each triangle \(D_z(g^{-1}\Delta)\) corresponds
		to a portion of the \(2m\)-dimensional unit ball, and its volume fraction equals the
		sum of the squared moduli of the corresponding frame coefficients of the normalized
		reproducing kernel.
		
		Summation over \(\GT\) counts each triangle of the tessellation once. The
		corresponding portions cover the whole ball and intersect only on sets of measure
		zero. Hence
		\begin{equation}\label{sum_integrals}
			\sum_{g\in\GT}\sum_{i+j+k=m-1}
			|\langle U_gf_{ijk},k_z\rangle_\alpha|^2
			=\frac{\lambda_{2m}(B^{2m})}
			{\lambda_{2m}(B^{2m})}=1.
		\end{equation}
		
		Summation over \(G\) counts each triangle three times, so the corresponding Berezin
		function is identically \(3\).
		
		The result follows from the criterion of Diamantis and Rolen
		\cite[Proposition~2.5]{DR}, whose proof extends directly to a finite union of
		orbits.
	\end{proof}
	
	\paragraph{Reducing the number of windows.}
	
	In Theorem~\ref{many}, the number of windows is the number of nonnegative integer
	solutions of \(i+j+k=m-1\), namely \(m(m+1)/2\). We show that this list can be shortened
	substantially.
	
	Write all the functions in \eqref{windows} with common denominator \(z^m(z-1)^m\). Their
	numerators are polynomials of degree at most \(m-1\), and the space of these polynomials
	has dimension \(m\).
	
	We first replace the original family by \(m\) functions while preserving the sum of
	their squared moduli. We then use the fact that the stabilizer of \(\Delta\) in the
	modular group has three elements.
	
	\begin{thm}\label{reduce}
		Let \(m\in\mathbb N\). The table gives the numbers of rational windows that suffice
		to construct a Parseval frame in \(A^2_{2m-1}(\HH)\).
		\[
		\begin{array}{c|c}
			\text{Group} & \text{Number of windows}\\ \hline
			\GT & m\\[2pt]
			\Gamma(2) & 2m\\[2pt]
			\mathrm{PSL}_2(\ZZ) & \lceil m/3\rceil
		\end{array}
		\]
		For \(\GT\) and \(G\), the windows can be chosen in the form
		\[
		\frac{P(z)}{z^m(z-1)^m},
		\qquad \deg P\leq m-1.
		\]
	\end{thm}
	
	\begin{proof}
		Consider the action of the transformation \(Rz=1/(1-z)\) on functions of the
		indicated form. Since
		\[
		Rz=-\frac1{z-1},
		\qquad
		Rz-1=-\frac z{z-1},
		\qquad
		(Rz)(Rz-1)=\frac z{(z-1)^2},
		\]
		we obtain
		\[
		U_R\left(\frac{P(z)}{z^m(z-1)^m}\right)
		=
		\frac{(z-1)^{m-1}P\left(-\frac1{z-1}\right)}
		{z^m(z-1)^m}.
		\]
		
		The action of \(U_R\) therefore preserves the common denominator and transforms the
		numerator according to
		\begin{equation}\label{polynomial-action}
			(\mathcal RP)(z)
			=(z-1)^{m-1}P\left(-\frac1{z-1}\right).
		\end{equation}
		
		In particular, for the numerators of the original windows we have
		\[
		\mathcal R\bigl(z^i(z-1)^j\bigr)
		=(-1)^{i+j}z^j(z-1)^k,
		\qquad i+j+k=m-1.
		\]
		The numerical factor in \eqref{windows} is symmetric under permutations of the
		indices. Hence
		\[
		U_Rf_{ijk}=(-1)^{i+j}f_{jki}.
		\]
		Thus \(U_R\) permutes the original windows up to sign.
		
		\medskip
		\noindent\textit{Construction of \(m\) windows for the theta group.}
		
		We use a basis of eigenfunctions of \(U_R\). Set \(\omega=e^{2\pi i/3}\) and
		consider the functions
		\[
		q_j(z)=
		\frac{(z+\omega)^j(z+\bar\omega)^{m-1-j}}
		{z^m(z-1)^m},
		\qquad j=0,\ldots,m-1.
		\]
		
		Each of these functions is an eigenfunction of \(U_R\). Indeed,
		\(1+\omega+\omega^2=0\) gives
		\[
		(z-1)(Rz+\omega)
		=-1+\omega(z-1)
		=\omega(z+\omega).
		\]
		Similarly,
		\[
		(z-1)(Rz+\bar\omega)
		=\bar\omega(z+\bar\omega).
		\]
		By \eqref{polynomial-action}, we obtain
		\[
		U_Rq_j
		=\omega^j\bar\omega^{m-1-j}q_j
		=\omega^{2j-(m-1)}q_j.
		\]
		
		The functions \(q_0,\ldots,q_{m-1}\) are linearly independent. Indeed, if a linear
		combination vanishes, multiplying by the common denominator and dividing by
		\((z+\bar\omega)^{m-1}\) gives
		\[
		\sum_{j=0}^{m-1}a_j
		\left(\frac{z+\omega}{z+\bar\omega}\right)^j=0.
		\]
		Since the linear fractional function \((z+\omega)/(z+\bar\omega)\) takes infinitely
		many values, all the coefficients \(a_j\) vanish.
		
		Thus the functions \(q_j\) form a basis for the space of rational functions with the
		prescribed denominator and numerators of degree at most \(m-1\).
		
		Write the original windows and the basis functions as columns
		\[
		f(z)=(f_{ijk}(z))_{i+j+k=m-1},
		\qquad
		q(z)=(q_0(z),\ldots,q_{m-1}(z))^t.
		\]
		Expanding each original window in this basis gives a constant matrix \(C\) of size
		\(\frac{m(m+1)}2\times m\) such that
		\[
		f(z)=Cq(z).
		\]
		
		We replace \(C\) with an \(m\times m\) matrix that preserves the sum of the squared
		moduli of the functions. The positive square root of \(C^*C\) has this property.
		
		Set
		\begin{equation}\label{matrix-windows}
			F(z)=(C^*C)^{1/2}q(z),
			\qquad
			F(z)=(F_0(z),\ldots,F_{m-1}(z))^t.
		\end{equation}
		Then
		\[
		\sum_{j=0}^{m-1}|F_j(z)|^2
		=F(z)^*F(z)
		=q(z)^*C^*Cq(z)
		=\sum_{i+j+k=m-1}|f_{ijk}(z)|^2.
		\]
		Evaluating at \(gz\) and multiplying both sides by \(|cz+d|^{-4m-2}\) gives
		\[
		\sum_{j=0}^{m-1}|(U_gF_j)(z)|^2
		=\sum_{i+j+k=m-1}|(U_gf_{ijk})(z)|^2.
		\]
		Thus replacing the original windows with \(F_0,\ldots,F_{m-1}\) preserves the
		contribution of each triangle to the Berezin function. By Theorem~\ref{many}, the
		orbits of these \(m\) functions under \(\GT\) form a Parseval frame.
		
		\medskip
		\noindent\textit{Action of the stabilizer on the new windows.}
		
		We show that the functions \(F_j\) have the same eigenvalues as the corresponding
		functions \(q_j\).
		
		Let \(D\) be the diagonal matrix with entries
		\[
		D_{jj}=\omega^{2j-(m-1)},
		\qquad j=0,\ldots,m-1.
		\]
		Then \(U_Rq=Dq\), where \(U_R\) acts componentwise.
		
		As shown above, \(U_R\) permutes the original windows up to sign. Thus there is a
		unitary signed permutation matrix \(S\) such that \(U_Rf=Sf\).
		
		From \(f=Cq\) we obtain
		\[
		U_Rf=CDq=SCq.
		\]
		The linear independence of the \(q_j\) gives \(CD=SC\). Consequently,
		\[
		D^*C^*CD=(CD)^*(CD)
		=(SC)^*(SC)=C^*C.
		\]
		Since \(D\) is unitary, \(C^*C\) commutes with \(D\). The positive square root of
		\(C^*C\) therefore also commutes with \(D\).
		
		By \eqref{matrix-windows}, we now have
		\[
		U_RF=(C^*C)^{1/2}Dq
		=D(C^*C)^{1/2}q=DF.
		\]
		Thus
		\begin{equation}\label{eigen-windows}
			U_RF_j=\omega^{2j-(m-1)}F_j,
			\qquad j=0,\ldots,m-1.
		\end{equation}
		
		\medskip
		\noindent\textit{Construction of windows for \(\Gamma(2)\).}
		
		We use the decomposition \eqref{theta-cosets}.
		Since \(U_{\sigma g}=U_gU_\sigma\) up to sign, the orbit of each \(F_j\) under
		\(\GT\) splits into two orbits under \(\Gamma(2)\).
		
		Thus \(\Gamma(2)\) requires at most the following \(2m\) windows.
		\[
		F_0,\ldots,F_{m-1},
		\qquad
		U_\sigma F_0,\ldots,U_\sigma F_{m-1}.
		\]
		
		\medskip
		\noindent\textit{Construction of windows for the modular group.}
		
		By \eqref{eigen-windows}, increasing \(j\) by one multiplies the eigenvalue by
		\(\omega^2\). Thus any three consecutive windows have distinct eigenvalues.
		
		Divide the list of windows into consecutive triples. If the last triple is missing
		one or two functions, fill it with zero functions. Set
		\begin{equation}\label{group-windows}
			H_\ell(z)=
			\frac{F_{3\ell}(z)+F_{3\ell+1}(z)+F_{3\ell+2}(z)}
			{\sqrt3},
			\qquad
			0\leq\ell<\lceil m/3\rceil.
		\end{equation}
		
		By \eqref{eigen-windows}, the common phase in \(U_{R^r}H_\ell\)
		disappears on taking the squared modulus. Hence
		\[
		\sum_{r=0}^2 |(U_{R^r}H_\ell)(z)|^2
		=\frac13\sum_{r=0}^2
		\left|\sum_{j=0}^2 \omega^{2rj}F_{3\ell+j}(z)\right|^2.
		\]
		For \(j,k\in\{0,1,2\}\), orthogonality of the powers of \(\omega\) gives
		\[
		\frac13\sum_{r=0}^2\omega^{2r(j-k)}=\delta_{jk},
		\]
		where \(\delta_{jk}\) equals \(1\) if \(j=k\) and \(0\) otherwise.
		Expanding the squared moduli therefore gives
		\begin{equation}\label{triple-windows}
			\sum_{r=0}^2|(U_{R^r}H_\ell)(z)|^2
			=\sum_{j=0}^2|F_{3\ell+j}(z)|^2.
		\end{equation}
		
		By the decomposition \eqref{cosets}, every element of the modular group is uniquely
		of the form \(R^rg\), with \(g\in\GT\) and \(r=0,1,2\). Since
		\(U_{R^rg}=U_gU_{R^r}\) up to sign, \eqref{triple-windows} gives
		\[
		\sum_{\gamma\in G}\sum_{\ell=0}^{\lceil m/3\rceil-1}
		|(U_\gamma H_\ell)(z)|^2
		=
		\sum_{g\in\GT}\sum_{j=0}^{m-1}|(U_gF_j)(z)|^2
		=K(z,z).
		\]
		Thus the union of the orbits of the \(H_\ell\) under \(G\) is a Parseval frame.
	\end{proof}
	
	\paragraph{The minimum number of windows.}
	
	For \(\GT\) and \(G\), we seek the minimum number of windows among
	constructions that preserve the contribution of each triangle.
	The rank of the kernel associated with one triangle gives the lower bound.
	
	Indeed, consider the function
	\[
	\sum_{i+j+k=m-1}|f_{ijk}(z)|^2.
	\]
	Multiplying by \(|z(z-1)|^{2m}\) gives a sum of squared moduli of polynomials of degree
	at most \(m-1\).
	
	For \(j=0\), these polynomials include nonzero multiples of all the monomials
	\[
	1,z,z^2,\ldots,z^{m-1}.
	\]
	They therefore span the full space of polynomials of degree at most \(m-1\).
	
	Consider the associated kernel
	\[
	L(z,w)=\sum_{i+j+k=m-1}
	f_{ijk}(z)\overline{f_{ijk}(w)}.
	\]
	Its rank is the dimension of the linear span of the functions \(f_{ijk}\), namely \(m\).
	
	Suppose that holomorphic functions \(h_1,\ldots,h_n\) satisfy
	\[
	\sum_{\ell=1}^n|h_\ell(z)|^2
	=\sum_{i+j+k=m-1}|f_{ijk}(z)|^2,
	\qquad z\in\HH,
	\]
	A kernel holomorphic in \(z\) and antiholomorphic in \(w\) is uniquely determined by its
	diagonal, so
	\[
	\sum_{\ell=1}^nh_\ell(z)\overline{h_\ell(w)}
	=L(z,w).
	\]
	The rank of the left-hand side is at most \(n\). Hence \(n\geq m\).
	
	For the theta group, one group element corresponds to each triangle. Preserving the
	contribution of each triangle therefore requires at least \(m\) windows.
	
	For the modular group, one window contributes three squared moduli corresponding to
	\(I,R,R^2\). Thus \(n\) windows must satisfy \(3n\geq m\), which gives
	\[
	n\geq\left\lceil\frac m3\right\rceil.
	\]
	
	Theorem~\ref{reduce} attains both bounds while preserving the contribution
	of each individual triangle.
	
	Consider a Parseval frame formed by the orbits of \(n\) windows
	\(h_1,\ldots,h_n\) under \(\Gamma\), and let \(\mathcal F_\Gamma\) be
	a fundamental domain for \(\Gamma\). Integrating the Berezin identity
	over \(\mathcal F_\Gamma\) with the hyperbolic measure and using
	\eqref{kernel} gives
	\[
	\frac{m}{2\pi}\int_{\mathcal F_\Gamma}\frac{dx\,dy}{y^2}
	=\sum_{j=1}^n\sum_{\gamma\in\Gamma}
	\int_{\mathcal F_\Gamma}|(U_\gamma h_j)(z)|^2 y^{2m-1}\,dx\,dy.
	\]
	The change of variables \(w=\gamma z\) gives
	\[
	\sum_{j=1}^n\sum_{\gamma\in\Gamma}
	\int_{\mathcal F_\Gamma}|(U_\gamma h_j)(z)|^2 y^{2m-1}\,dx\,dy
	=\sum_{j=1}^n\sum_{\gamma\in\Gamma}
	\int_{\gamma\mathcal F_\Gamma}|h_j(w)|^2(\operatorname{Im}w)^{2m-1}
	\,d\lambda_2(w).
	\]
	The translates of \(\mathcal F_\Gamma\) cover \(\HH\) up to null sets
	and have pairwise disjoint interiors. Consequently,
	\[
	\sum_{j=1}^n\sum_{\gamma\in\Gamma}
	\int_{\gamma\mathcal F_\Gamma}|h_j(w)|^2(\operatorname{Im}w)^{2m-1}
	\,d\lambda_2(w)
	=\sum_{j=1}^n\|h_j\|_\alpha^2.
	\]
	Since the norm of every element of a Parseval frame is at most one, we obtain
	\[
	n\geq
	\frac{m}{2\pi}
	\int_{\Gamma\backslash\HH}\frac{dx\,dy}{y^2}.
	\]
	
	The hyperbolic areas of fundamental domains for \(\GT\), \(\Gamma(2)\), and \(G\) are
	\(\pi\), \(2\pi\), and \(\pi/3\), respectively. Thus the general lower bounds on the
	number of windows are
	\[
	n_{\GT}\geq\left\lceil\frac m2\right\rceil,
	\qquad
	n_{\Gamma(2)}\geq m,
	\qquad
	n_G\geq\left\lceil\frac m6\right\rceil.
	\]
	These bounds agree with the density theorem for discrete series representations \cite{RV}.
	
	\paragraph{Corollary. Explicit frame vectors for the modular group.}
	
	For each of the weights \(1,3,5\), the corresponding function below
	generates a Parseval frame under the modular group.
	
	\medskip
	\noindent\textbf{Weight \(1\).}
	\[
	H_1(z)=\frac{1}{\pi\sqrt3\,z(z-1)}.
	\]
	
	\noindent\textbf{Weight \(3\).}
	\[
	H_3(z)=\frac{2}{\pi\sqrt3\,z^2(z-1)^2}.
	\]
	
	\noindent\textbf{Weight \(5\).}
	\[
	H_5(z)=
	\frac{2\bigl[6+(\sqrt{10}-4)(z^2-z+1)\bigr]}
	{3\pi\sqrt5\,z^3(z-1)^3}.
	\]
	
	We explain how these functions arise. At weight \(1\), divide the window in
	Theorem~\ref{one} by \(\sqrt3\), since each triangle of the tessellation is counted
	three times.
	
	At weight \(3\), formula \eqref{windows} gives three functions with common denominator
	\(z^2(z-1)^2\) and numerators proportional to \(1,z-1,z\). All three functions are
	obtained from \(H_3\) by the action of the stabilizer of the triangle. Indeed,
	\[
	(U_RH_3)(z)=
	\frac{2(z-1)}{\pi\sqrt3\,z^2(z-1)^2},
	\qquad
	(U_{R^2}H_3)(z)=
	-\frac{2z}{\pi\sqrt3\,z^2(z-1)^2}.
	\]
	
	At weight \(5\), the numerator space has dimension three. Each of the eigenvalues
	\(1,\omega,\omega^2\) has a one-dimensional eigenspace. Formula \eqref{group-windows}
	therefore allows us to combine the three windows into one.
	
	For all three functions, direct substitution into \eqref{polynomial-action} gives
	\[
	\sum_{r=0}^2|(U_{R^r}H_{2m-1})(z)|^2
	=\sum_{i+j+k=m-1}|f_{ijk}(z)|^2,
	\qquad m=1,2,3.
	\]
	Thus the three images of a single window recover the contribution of one triangle to the
	Berezin function.
	
\paragraph{Acknowledgments.}
The authors thank ChatGPT (OpenAI) for discussing the geometric idea of this work, assisting
in the search for explicit formulas for frame vectors, checking computations, and helping
prepare the text and illustrations. The authors take full responsibility for the content of
the article and the correctness of its results.

\end{document}